\documentclass[preprint,12pt]{elsarticle}

\usepackage[T1]{fontenc}
\usepackage[utf8]{inputenc}
\usepackage{amsmath, amssymb, amsthm, mathtools, enumitem}
\usepackage{graphicx}

\usepackage[hyphens]{url}
\usepackage[colorlinks=true,citecolor=blue,linkcolor=blue,urlcolor=blue]{hyperref}
\usepackage{xurl}

\newcommand{\doi}[1]{\url{https://doi.org/#1}}

\usepackage{tikz, float, subcaption}
\usetikzlibrary{arrows.meta, shapes.geometric}

\newtheorem{theorem}{\bf Theorem}[section]
\newtheorem{lemma}[theorem]{Lemma}
\newtheorem{corollary}[theorem]{Corollary}
\newtheorem{proposition}[theorem]{Proposition}
\theoremstyle{definition}
\newtheorem{definition}[theorem]{Definition}
\newtheorem{problem}[theorem]{Problem}

\journal{}
\begin{document}

\begin{frontmatter}

\title{On the decomposability into trails of\\tournaments and complete multigraphs}

\author[inst1]{Angel Beshirov}
\ead{angelbeshirov97@gmail.com}

\author[inst2,inst3,inst4]{Ivan Damnjanović\corref{cor1}}
\ead{ivan.damnjanovic@turing.mi.sanu.ac.rs}

\author[inst2]{Žarko Ranđelović}
\ead{zarko.randjelovic@turing.mi.sanu.ac.rs}

\author[inst5]{Joshua Shaw}
\ead{shawjoshua265@gmail.com}

\author[inst6]{Quanyu Tang}
\ead{tang\_quanyu@163.com}

\affiliation[inst1]{
  city={Warsaw},
  country={Poland}
}

\affiliation[inst2]{
  organization={Mathematical Institute of the Serbian Academy of Sciences and Arts},
  city={Belgrade},
  country={Serbia}
}

\affiliation[inst3]{
  organization={Faculty of Electronic Engineering, University of Ni\v{s}},
  city={Ni\v{s}},
  country={Serbia}
}

\affiliation[inst4]{
  organization={FAMNIT, University of Primorska},
  city={Koper},
  country={Slovenia}
}

\affiliation[inst5]{
  city={Preston},
  country={United Kingdom}
}

\affiliation[inst6]{
  organization={School of Mathematical Sciences, University of Science and Technology of China},
  city={\\Hefei},
  country={P.~R.~China}
}

\cortext[cor1]{Corresponding author.}

\begin{abstract}
Let $m(G)$ denote the number of edges of a graph $G$, and let $o(G)$ denote the number of vertices of odd degree. A universally decomposable graph is a connected graph $G$ such that for every $k \in \mathbb{N}$ with $k \ge \frac{o(G)}{2}$ and $a_1, a_2, \ldots, a_k \in \mathbb{N}$ with $\sum_{j = 1}^k a_j = m(G)$, the edges of $G$ can be decomposed into $k$ trails of lengths $a_1, a_2, \ldots, a_k$, respectively. Bouchet and L\'{o}pez Bracho proved that all complete graphs are universally decomposable. We provide a substantially simpler proof of this result, which also applies to all complete multigraphs with a fixed edge multiplicity. We then turn to tournaments. We show that universally decomposable tournaments exist for every order, while for every even $n \ge 16$, there exists a near-regular tournament of order $n$ that is not universally decomposable. We also verify that all near-regular tournaments of order at most $11$ are universally decomposable. Finally, we prove that among all tournaments of a given order, the transitive tournament uniquely minimizes the number of multisets of positive trail lengths that can arise from decompositions of the arc set into directed trails.
\end{abstract}


\end{frontmatter}

\section{Introduction}

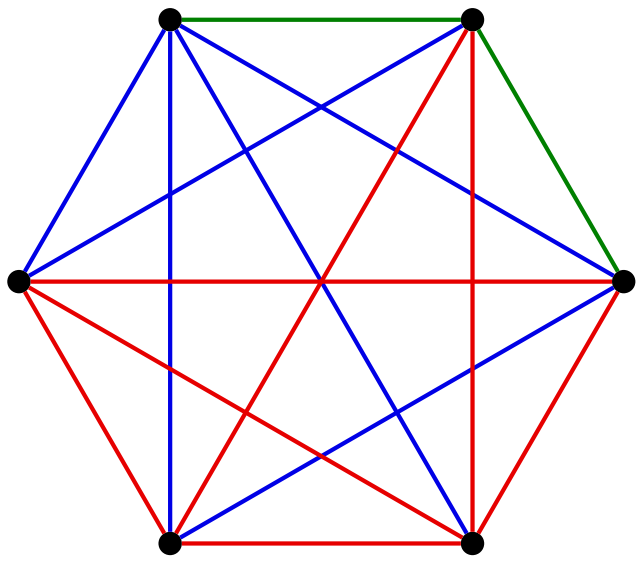
\begin{figure}[H]
    \centering
    \begin{tikzpicture}
        \tikzstyle{vertex}=[draw,circle,minimum size=4pt,inner sep=1pt,fill=black]
        \tikzstyle{redge}=[draw,thick,green!50!black]
        \tikzstyle{bedge}=[draw,thick,blue!90!black]
        \tikzstyle{gedge}=[draw,thick,red!90!black]
        
        \node[vertex] (0) at (0:2) {};
        \node[vertex] (1) at (60:2) {};
        \node[vertex] (2) at (120:2) {};
        \node[vertex] (3) at (180:2) {};
        \node[vertex] (4) at (240:2) {};
        \node[vertex] (5) at (300:2) {};
        
        \path[redge] (0) -- (1);
        \path[redge] (1) -- (2);
        
        \path[bedge] (1) -- (3);
        \path[bedge] (3) -- (2);
        \path[bedge] (2) -- (0);
        \path[bedge] (0) -- (4);
        \path[bedge] (2) -- (4);
        \path[bedge] (5) -- (2);
    
        \path[gedge] (3) -- (0);
        \path[gedge] (3) -- (4);
        \path[gedge] (3) -- (5);
        \path[gedge] (1) -- (4);
        \path[gedge] (5) -- (0);
        \path[gedge] (5) -- (1);
        \path[gedge] (5) -- (4);
    \end{tikzpicture}
    \caption{A decomposition of the edges of $K_6$ into trails of lengths $2, 6, 7$. The colors green, blue and red encode the three trails, respectively.}
    \label{k6_decomp}
\end{figure}

Can the edges of the complete graph $K_6$ be decomposed into three trails of lengths $2, 6, 7$? As it turns out, the answer is yes, as shown in Figure~\ref{k6_decomp}.

This leads to the natural question of which sequences of positive trail lengths can arise from decompositions of the edges of $K_n$ into trails, for a given $n \in \mathbb{N}$, where $\mathbb{N}$ is the set of positive integers.

If $n$ is odd, then $K_n$ is Eulerian, so its edges can be decomposed into trails with any prescribed sequence of positive lengths whose sum is $\binom{n}{2}$. On the other hand, if $n$ is even, then all the vertices of $K_n$ have odd degree, and hence at least $\frac{n}{2}$ trails are required in any decomposition. As proved by Bouchet and L\'{o}pez Bracho \cite{BouLoBra1982} in 1982, this necessary condition is also sufficient.

\begin{theorem}[\hspace{1sp}{\cite{BouLoBra1982}}]\label{initial_th}
    Suppose that $n \in \mathbb{N}$ is even. Let $k \in \mathbb{N}$ with $k \ge \frac{n}{2}$, and let $a_1, a_2, \ldots, a_k \in \mathbb{N}$ such that $\sum_{j = 1}^k a_j = \binom{n}{2}$. Then the edges of $K_n$ can be decomposed into $k$ trails of lengths $a_1, a_2, \ldots, a_k$, respectively.
\end{theorem}

Motivated by Theorem \ref{initial_th}, Bouchet and L\'{o}pez Bracho introduced the notion of universal decomposability as follows. For a given graph $G$, let $V(G)$ and $E(G)$ denote its vertex set and edge set, respectively, let $m(G) \coloneqq |E(G)|$, and let $o(G)$ denote the number of vertices of odd degree.

\begin{definition}[\hspace{1sp}{\cite{BouLoBra1982}}]\label{main_def}
    A connected graph~$G$ is \emph{universally decomposable} if, for every $k \in \mathbb{N}$ with $k \ge \frac{o(G)}{2}$ and $a_1, a_2, \ldots, a_k \in \mathbb{N}$ with $\sum_{j = 1}^k a_j = m(G)$, the edges of $G$ can be decomposed into $k$ trails of lengths $a_1, a_2, \ldots, a_k$, respectively.
\end{definition}

\noindent
In terms of Definition \ref{main_def}, Theorem \ref{initial_th} essentially states that all complete graphs are universally decomposable.

The investigation of universal decomposability and related concepts has been continued by many researchers over recent decades. L\'{o}pez Bracho~\cite{LoBra1983} investigated the related problem of edge factorizations into trails, while Bouchet and Fouquet \cite{BouFou1983} later studied occurrences of near-universal edge decomposability or factorizability. Balister \cite{Balister2001, BalDense2003, BalDigr2003} investigated universal decomposability in the context of closed trails, motivating other researchers to study similar properties for open trails, closed trails or both, in complete multigraphs and complete bipartite (multi)graphs; see~\cite{CiEgaWoz2009, CiGor2008, CiGor2010, HorWoz2003}.

The notion of universal decomposability can naturally be extended to directed graphs. For a given directed graph $D$, let $V(D)$ and $A(D)$ denote its vertex set and arc set, respectively, let $m(D) \coloneqq |A(D)|$, and let $o(D)$ denote the number of vertices of odd total degree.

\begin{definition}\label{direct_def}
    A weakly connected directed graph~$D$ is \emph{universally decomposable} if, for every $k \in \mathbb{N}$ with $k \ge \frac{o(D)}{2}$ and $a_1, a_2, \ldots, a_k \in \mathbb{N}$ with $\sum_{j = 1}^k a_j = m(D)$, the arcs of $D$ can be decomposed into $k$ directed trails of lengths $a_1, a_2, \ldots, a_k$, respectively.
\end{definition}

Balister~\cite{BalDigr2003} solved the realizability problem for closed directed trails in all complete directed graphs in which every two distinct vertices are joined by an arc in each direction. Subsequently, Cichacz and G\"{o}rlich \cite{CiGor2011} studied similar problems for open directed trails in complete directed graphs and complete bipartite directed graphs.

Motivated by the existing results, we begin by providing a substantially simpler proof of Theorem \ref{initial_th}. Although Theorem \ref{initial_th} is the starting point of an entire line of related research, the proof given in \cite{BouLoBra1982} is long and technical, making a short and self-contained argument desirable. Our proof uses a standard induction argument and also directly applies to complete multigraphs with any fixed edge multiplicity. For $n, p \in \mathbb{N}$, let $K_n^p$ denote the multigraph on $n$ vertices in which every two distinct vertices are joined by $p$ parallel edges. Our initial result can be stated as follows.

\begin{theorem}\label{multi_th}
    For every $n, p \in \mathbb{N}$, the multigraph $K_n^p$ is universally decomposable.
\end{theorem}

We next consider the universal decomposability problem for tournaments. A tournament is \emph{regular} if all of its out-degrees are equal, and \emph{near-regular} if the out-degrees of any two vertices differ by at most one. Clearly, a tournament that is universally decomposable must be near-regular. Our main results for tournaments show that, although universal decomposability can always be attained by a suitable orientation of the edges of every complete graph, not every near-regular tournament has this property.

\begin{theorem}\label{good_tour_th}
    For every $n \in \mathbb{N}$, there exists a universally decomposable tournament of order $n$.
\end{theorem}
\begin{theorem}\label{bad_tour_th}
    For every even $n \ge 16$, there exists a near-regular tournament of order $n$ that is not universally decomposable.
\end{theorem}

We complement Theorem \ref{bad_tour_th} by showing that all near-regular tournaments of order up to $11$ are universally decomposable. For odd orders, this is straightforward, while for even orders, we verify it by a computer search.
 
\begin{proposition}\label{comp_prop}
    For every $n \in \{ 1, 2, \ldots, 11 \}$, all near-regular tournaments of order $n$ are universally decomposable.
\end{proposition}

Finally, we consider a related extremal problem. For a tournament $D$, let $\mathcal{L}(D)$ denote the set of all multisets $\{a_1, a_2, \ldots, a_k\}$ of positive integers such that the arcs of $D$ can be decomposed into $k$ directed trails of lengths $a_1, a_2, \ldots, a_k$, respectively. A tournament $D$ is \emph{transitive} if $(v_1, v_3) \in A(D)$ holds for all $v_1, v_2, v_3 \in V(D)$ such that $(v_1, v_2), (v_2, v_3) \in A(D)$. For every $n \in \mathbb{N}$, we let $\mathrm{TT}_n$ denote the transitive tournament of order $n$. We show that $\mathrm{TT}_n$ realizes the fewest multisets of directed trail lengths among all tournaments of order $n$, in the following strong sense.
 
\begin{theorem}\label{trans_th}
    For every tournament $D$ of order $n \in \mathbb{N}$, we have $\mathcal{L}(\mathrm{TT}_n) \subseteq \mathcal{L}(D)$, with equality if and only if $D$ is transitive.
\end{theorem}

The rest of the paper is organized as follows. In Section \ref{sc_multi}, we prove Theorem \ref{multi_th} with a simpler method than the proof of Theorem \ref{initial_th} given in~\cite{BouLoBra1982}. In Section \ref{sc_tour}, we investigate universal decomposability in tournaments and prove Theorems \ref{good_tour_th} and \ref{bad_tour_th}, as well as Proposition~\ref{comp_prop}. Subsequently, we prove Theorem \ref{trans_th} in Section \ref{sc_trans}. Finally, Section~\ref{sc_conc} concludes the paper with a brief summary and some possible directions for future research.

\section{Universal decomposability of complete multigraphs}\label{sc_multi}

In this section, we investigate the complete multigraphs $K_n^p$ and prove that they are all universally decomposable. If $n$ is odd or $p$ is even, then $K_n^p$ is Eulerian, so any required sequence of trail lengths can be obtained by splitting an Eulerian circuit accordingly. Thus, it remains to consider the case where $n$ is even and $p$ is odd. In this case, all the vertices of $K_n^p$ have odd degree, so it suffices to show that any sequence of $\frac{n}{2}$ trail lengths can be realized. Indeed, any sequence with more than $\frac{n}{2}$ entries can be realized by first combining some of its entries until exactly $\frac{n}{2}$ remain, realizing the resulting sequence, and then splitting the corresponding trails accordingly.

Recall that if the starting and the ending vertex of a trail coincide, then we call it closed, and otherwise, we call it open. Thus, we consider a trail of length zero to be closed. For any two trails $T_1$ and $T_2$ such that the ending vertex of $T_1$ coincides with the starting vertex of $T_2$, let $T_1 \circ T_2$ denote their concatenation. Now, we prove Theorem~\ref{multi_th} by induction. The induction step relies on the following lemma.

\begin{lemma}\label{bip_lemma}
    Let $n \in \mathbb{N}$ be even and let $G$ be a multigraph on $n$ vertices with an open Eulerian trail. Let $p \in \mathbb{N}$ be odd and let $G'$ be obtained from $G$ by adding two vertices, joining them by $p$ parallel edges and joining each of them to every vertex of $G$ also by $p$ parallel edges. Then for all $a, b \in \mathbb{N}$ with $a + b = m(G')$, the edges of $G'$ can be decomposed into two open trails of lengths $a$ and $b$.
\end{lemma}
\begin{proof}
    Let $T \coloneqq u_0 u_1 u_2 \cdots u_t$, where $t \in \mathbb{N}$, be an open Eulerian trail of $G$, and let $v_0, v_1$ be the two vertices of $G'$ not originating from $G$. Note that the graph $G'$ has exactly four vertices of odd degree: $v_0$, $v_1$, $u_0$ and $u_t$. We carry out the proof by constructing an open trail $T_1$ of length $a$ in $G'$ such that all the edges of $G' - E(T_1)$ lie in one component and exactly two of its vertices have odd degree. In that case, $G' - E(T_1)$ has an open Eulerian trail $T_2$ of length~$b$, making $T_1 \sqcup T_2$ the desired decomposition of $E(G')$.

    For any $j \in \{ 0, 1, 2, \ldots, p \}$, let $S(j)$ be a trail of length $j$ in $G'$ in which the vertices $v_0$ and $v_1$ occur alternately, starting from $v_0$. If $a \le t + 1$, then setting $T_1 \coloneqq u_0 u_1 \cdots u_{a - 1} v_0$ completes the proof. On the other hand, if $t + 1 < a \le t + p + 1$, then setting $T_1 \coloneqq T \circ u_t v_0 \circ S(a - t - 1)$ completes the proof.

    \pagebreak
    Now, suppose that $a > t + p + 1$, and let $V(G') = \{ v_0, v_1, w_1, w_2, \ldots, w_n \}$. If $a - (t + p)$ is even, then we can construct the desired $T_1$ by iteratively concatenating $T \circ u_t v_0 \circ S(p - 1)$ with as many trails of the form $v_0 w_j v_1$ or $v_1 w_j v_0$ as required. On the other hand, if $a - (t + p)$ is odd, then we can construct the desired $T_1$ by iteratively concatenating $T \circ u_t v_0 \circ S(p)$ with as many trails of the form $v_0 w_j v_1$ or $v_1 w_j v_0$ as required.
\end{proof}

\noindent
We are now in a position to prove Theorem \ref{multi_th}.

\begin{proof}[Proof of Theorem \ref{multi_th}]
    By the remarks at the beginning of this section, we can assume that $n$ is even and $p$ is odd. Let $a_1, a_2, \ldots, a_\frac{n}{2} \in \mathbb{N}$ be such that $\sum_{j = 1}^{\frac{n}{2}} a_j = p \binom{n}{2}$. It suffices to prove that the edge set of $K_n^p$ can be decomposed into $\frac{n}{2}$ trails of lengths $a_1, a_2, \ldots, a_\frac{n}{2}$, respectively.

    We carry out the proof by induction. The result trivially holds for $n = 2$, so we suppose that $n \ge 4$. Without loss of generality, we can assume that $a_1 \le a_2 \le a_3 \le \cdots \le a_\frac{n}{2}$. Then $\sum_{j = 1}^{\frac{n}{2} - 2} a_j \le p \binom{n - 2}{2} - p$. Indeed, the inequality trivially holds if $n = 4$, while for $n \ge 6$, we have
    \[
        x \coloneqq \frac{a_1 + a_2 + \cdots + a_{\frac{n}{2} - 2}}{\frac{n}{2} - 2} \le \frac{a_{\frac{n}{2} - 1} + a_\frac{n}{2}}{2},
    \]
    hence $p \binom{n}{2} \ge (\frac{n}{2} - 2)x + 2x$, which implies $x \le p(n - 1)$, i.e., $\sum_{j = 1}^{\frac{n}{2} - 2} a_j \le p(\frac{n}{2} - 2)(n - 1) = p\binom{n - 2}{2} - p$.
    
    Now, let $v_0$ and $v_1$ be two arbitrary distinct vertices of $K_n^p$, and let $r \coloneqq p \binom{n - 2}{2} - \sum_{j = 1}^{\frac{n}{2} - 2} a_j$. By induction, the edges of $K_n^p - \{ v_0, v_1 \}$ can be decomposed into trails $T_1, T_2, \ldots, T_{\frac{n}{2} - 1}$ of lengths $a_1, a_2, \ldots, a_{\frac{n}{2} - 2}, r$, respectively. Note that all of these $\frac{n}{2} - 1$ trails must be open. Thus, if we let $G' \coloneqq K_n^p - \bigcup_{j = 1}^{\frac{n}{2} - 2} E(T_j)$, then by Lemma \ref{bip_lemma}, the edges of $G'$ can be decomposed into trails $T_{\frac{n}{2} - 1}'$ and $T_\frac{n}{2}'$ of lengths $a_{\frac{n}{2} - 1}$ and $a_\frac{n}{2}$, respectively. Therefore, $\bigsqcup_{j = 1}^{\frac{n}{2} - 2} T_j \sqcup T_{\frac{n}{2} - 1}' \sqcup T_\frac{n}{2}'$ is the desired decomposition of the edge set of $K_n^p$.
\end{proof}

\noindent
Theorem \ref{initial_th} now follows as a direct corollary of Theorem \ref{multi_th} for the case $p = 1$.

\section{Universal decomposability in tournaments}\label{sc_tour}

In the present section, we investigate the universal decomposability of tournaments. We begin by introducing some notation. For a directed graph~$D$ and $v \in V(D)$, let $d_D^+(v)$ and $d_D^-(v)$ denote the out-degree and the in-degree of $v$, respectively, and let $\delta_D(v) \coloneqq d_D^+(v) - d_D^-(v)$ denote the degree difference of $v$. Moreover, let $\overleftarrow{D}$ denote the converse of $D$, i.e., the directed graph obtained from $D$ by reversing all of its arcs. Since reversing a directed trail yields a directed trail of the same length, a directed graph is universally decomposable if and only if its converse is. Finally, we use the notions of open and closed trails, as well as the concatenation $T_1 \circ T_2$, for directed trails in the same way as in Section \ref{sc_multi}.

Observe that, by Definition \ref{direct_def}, a universally decomposable tournament of odd order has an Eulerian directed trail, so it must be regular. Conversely, a regular tournament of odd order is Eulerian, hence it is universally decomposable. Moreover, every near-regular tournament of odd order is regular. Thus, a tournament of odd order is universally decomposable if and only if it is regular, which in turn holds if and only if it is near-regular. Regular tournaments of every odd order $n \in \mathbb{N}$ exist; for example, one can take the tournament with vertex set $\mathbb{Z}_n$ in which $(v, v + s)$ is an arc for every $v \in \mathbb{Z}_n$ and $s \in \{ 1, 2, \ldots, \frac{n - 1}{2} \}$.

In the rest of the section, we mostly consider tournaments of even order. As noted in the introduction, every universally decomposable tournament is near-regular. Thus, if such a tournament has even order $n$, then $\frac{n}{2}$ of its vertices have degree difference $1$, while the other $\frac{n}{2}$ have degree difference $-1$. In Subsections \ref{ssc_good} and \ref{ssc_bad}, we prove Theorems \ref{good_tour_th} and \ref{bad_tour_th}, respectively, and in Subsection \ref{ssc_small}, we prove Proposition \ref{comp_prop}.

\subsection{Universally decomposable tournaments}\label{ssc_good}

In this subsection, we show how the idea used to prove Theorem \ref{multi_th} can be adapted to directed graphs in order to prove Theorem \ref{good_tour_th}. The following lemma mirrors Lemma~\ref{bip_lemma}.

\begin{lemma}\label{dir_bip_lemma}
    Let $n \in \mathbb{N}$ be even and let $D$ be a directed graph on $n$ vertices such that $V(D) = V^+ \sqcup V^-$, with $|V^+| = |V^-| = \frac{n}{2}$. Suppose that $D$ has an open Eulerian directed trail that starts at a vertex of $V^+$ and ends at a vertex of $V^-$. Let $D'$ be obtained from $D$ by adding two vertices $v^+$ and $v^-$, together with the arc $(v^+, v^-)$, the arcs $(v^+, u)$ and $(u, v^-)$ for every $u \in V^+$, and the arcs $(v^-, u)$ and $(u, v^+)$ for every $u \in V^-$. Then for all $a, b \in \mathbb{N}$ with $a + b = m(D')$, the arcs of $D'$ can be decomposed into two open directed trails of lengths $a$ and $b$.
\end{lemma}
\begin{proof}
    Let $T \coloneqq u_0 u_1 u_2 \cdots u_t$, where $t \in \mathbb{N}$, be an open Eulerian directed trail of $D$ such that $u_0 \in V^+$ and $u_t \in V^-$. Note that the directed graph $D'$ has exactly four vertices of nonzero degree difference: $v^+$, $v^-$, $u_0$ and $u_t$, with $\delta_{D'}(v^+) = \delta_{D'}(u_0) = 1$ and $\delta_{D'}(v^-) = \delta_{D'}(u_t) = -1$. We carry out the proof by constructing an open directed trail $T_1$ of length $a$ in $D'$ that starts in $\{u_0, v^+\}$ and ends in $\{u_t, v^-\}$, such that all the arcs of $D' - A(T_1)$ lie in one weak component. In that case, $D' - A(T_1)$ has an open Eulerian directed trail $T_2$ of length $b$, making $T_1 \sqcup T_2$ the desired decomposition of $A(D')$.

    If $a = 1$, then setting $T_1 \coloneqq u_0 v^-$ completes the proof. On the other hand, if $2 \le a \le t + 2$, then the proof is completed by setting $T_1 \coloneqq u_0 u_1 \cdots u_{a - 2} v^- u_t$ if $u_{a - 2} \in V^+$, and $T_1 \coloneqq u_0 u_1 \cdots u_{a - 2} v^+ v^-$ if $u_{a - 2} \in V^-$.

    Now, suppose that $a \ge t + 3$, and write $a - (t + 1) = 4q + r$ with $q \in \mathbb{N} \cup \{ 0 \}$ and $r \in \{0, 1, 2, 3 \}$. Since $a \le t + 2n$, we have $q \le \frac{n}{2} - 1$, so we can choose distinct vertices $w_1, w_2, \ldots, w_q \in V^+ \setminus \{u_0\}$ and distinct vertices $z_1, z_2, \ldots, z_q \in V^- \setminus \{u_t\}$. Let $Q \coloneqq v^+ w_1 v^- z_1 v^+ \cdots v^+ w_q v^- z_q v^+$. Then setting
    \[
        T_1 \coloneqq \begin{cases}
            Q \circ v^+ u_0 \circ T, & \text{if } r = 0,\\
            T \circ u_t v^+ \circ Q \circ v^+ v^-, & \text{if } r = 1,\\
            T \circ u_t v^+ \circ Q \circ v^+ u_0 v^-, & \text{if } r = 2,\\
            T \circ u_t v^+ \circ Q \circ v^+ u_0 v^- u_t, & \text{if } r = 3,
        \end{cases}
    \]
    completes the proof.
\end{proof}

\begin{figure}[t]
    \centering
    \begin{tikzpicture}
        \tikzstyle{vertex}=[draw,circle,minimum size=4pt,inner sep=1pt,fill=black]
        \tikzstyle{set}=[draw,thick,ellipse,minimum width=3cm,minimum height=1.3cm]
        \tikzstyle{arcstyle}=[draw,thick,-{Stealth[length=2.5mm]}]

        \node[set,label=above:{$V^+$}] (Vp) at (0,2) {};
        \node[set,label=below:{$V^-$}] (Vm) at (0,-2) {};

        \node[vertex,label=right:{$u_0$}] (u0) at (0,2) {};
        \node[vertex,label=right:{$u_t$}] (ut) at (0,-2) {};
        \node[vertex,label=left:{$v^+$}] (vp) at (-4,0) {};
        \node[vertex,label=right:{$v^-$}] (vm) at (4,0) {};

        \path[arcstyle] (vp) -- (Vp);
        \path[arcstyle] (Vp) -- (vm);
        \path[arcstyle] (vm) -- (Vm);
        \path[arcstyle] (Vm) -- (vp);
        \path[arcstyle] (vp) .. controls (-3.5,5.2) and (3.5,5.2) .. (vm);

        \draw[thick,-{Stealth[length=2.5mm]}]
            plot[domain=0:3.59,samples=301,smooth] ({0.12*sin(\x/0.359*360)},{1.92-\x})
            -- (0,-1.92);
    \end{tikzpicture}
    \caption{The structure of the directed graph $D'$ from Lemma \ref{dir_bip_lemma}. An arrow from a vertex to a set represents the arcs from the vertex to all the vertices of the set, and an arrow from a set to a vertex represents the arcs from all the vertices of the set to the vertex. The wavy line represents the open Eulerian directed trail $T$ of $D$ from $u_0$ to $u_t$, whose internal vertices are omitted.}
    \label{dir_bip_lemma_fig}
\end{figure}
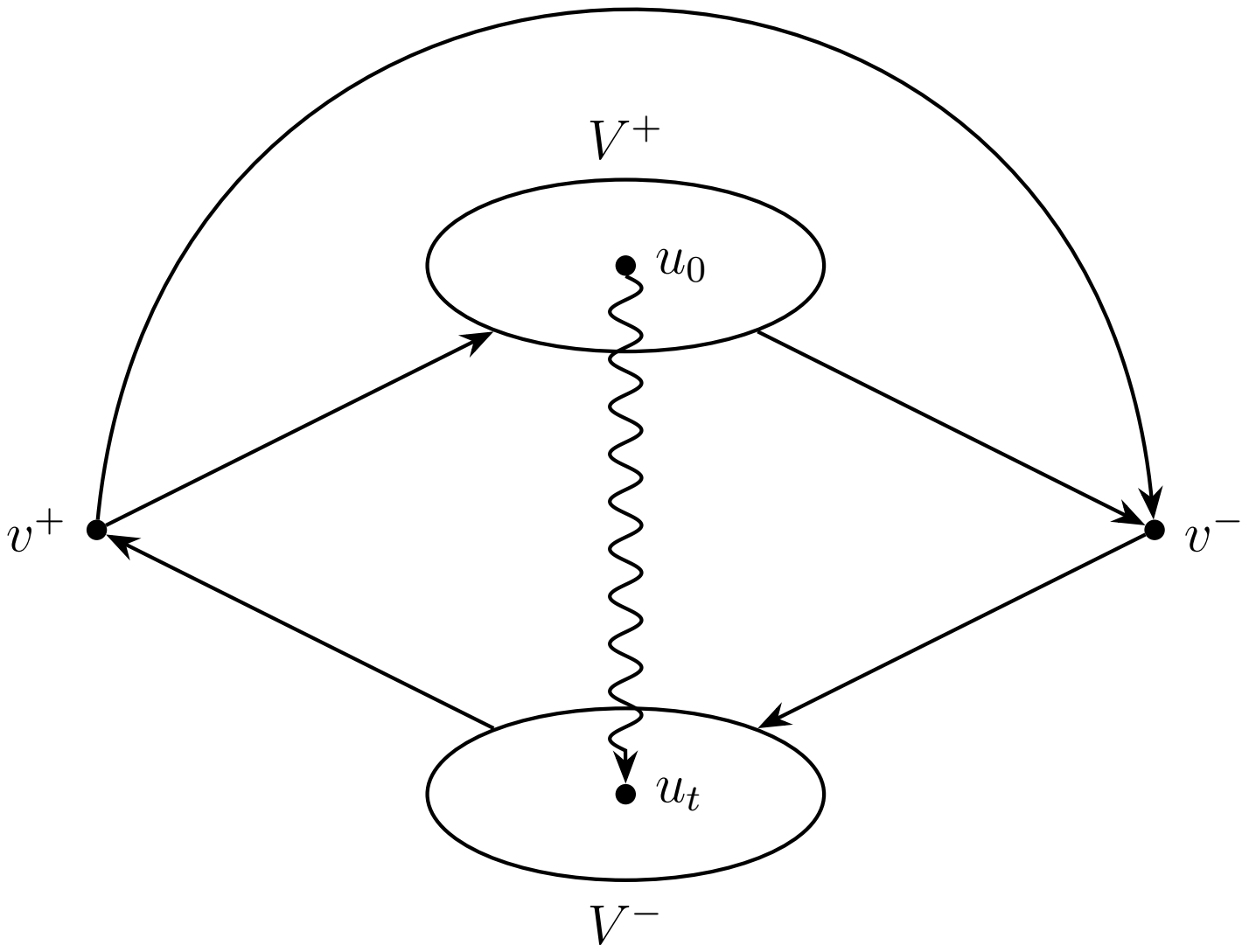

The directed graph $D'$ from Lemma \ref{dir_bip_lemma} is illustrated in Figure \ref{dir_bip_lemma_fig}. We now use Lemma \ref{dir_bip_lemma} to show that the universal decomposability of a tournament of even order is preserved under the following extension by two vertices.

\begin{proposition}\label{tour_step_prop}
    Let $D$ be a universally decomposable tournament of even order $n \in \mathbb{N}$, and let $V^+$ and $V^-$ be the sets of vertices of $D$ with degree difference $1$ and $-1$, respectively. Let $D'$ be the tournament obtained from $D$ by adding two vertices $v^+$ and $v^-$, together with the arc $(v^+, v^-)$, the arcs $(v^+, u)$ and $(u, v^-)$ for every $u \in V^+$, and the arcs $(v^-, u)$ and $(u, v^+)$ for every $u \in V^-$. Then $D'$ is universally decomposable.
\end{proposition}
\begin{proof}
    As in Section \ref{sc_multi}, it suffices to show that for any $a_1, a_2, \ldots, a_{\frac{n}{2} + 1} \in \mathbb{N}$ with $a_1 \le a_2 \le \cdots \le a_{\frac{n}{2} + 1}$ and $\sum_{j = 1}^{\frac{n}{2} + 1} a_j = \binom{n + 2}{2}$, the arcs of $D'$ can be decomposed into $\frac{n}{2} + 1$ directed trails of lengths $a_1, a_2, \ldots, a_{\frac{n}{2} + 1}$, respectively. Moreover, the same argument as in the proof of Theorem \ref{multi_th} gives $\sum_{j = 1}^{\frac{n}{2} - 1} a_j \le \binom{n}{2} - 1$.

    Let $r \coloneqq \binom{n}{2} - \sum_{j = 1}^{\frac{n}{2} - 1} a_j$. Since $D$ is universally decomposable, its arcs can be decomposed into directed trails $T_1, T_2, \ldots, T_{\frac{n}{2}}$ of lengths $a_1, a_2, \ldots, a_{\frac{n}{2} - 1}, r$, respectively. Clearly, each of these $\frac{n}{2}$ directed trails starts in $V^+$ and ends in $V^-$. Thus, if we let $D'' \coloneqq D' - \bigcup_{j = 1}^{\frac{n}{2} - 1} A(T_j)$, then by Lemma~\ref{dir_bip_lemma}, the arcs of $D''$ can be decomposed into directed trails $T'_{\frac{n}{2}}$ and $T'_{\frac{n}{2} + 1}$ of lengths $a_{\frac{n}{2}}$ and $a_{\frac{n}{2} + 1}$, respectively. Therefore, $\bigsqcup_{j = 1}^{\frac{n}{2} - 1} T_j \sqcup T'_{\frac{n}{2}} \sqcup T'_{\frac{n}{2} + 1}$ is the desired decomposition of $A(D')$.
\end{proof}

Observe that the unique tournament of order two is trivially universally decomposable. Thus, repeated application of Proposition \ref{tour_step_prop} yields the following result.

\begin{corollary}\label{rot_tour_cor}
    Let $n \in \mathbb{N}$ be even and let $D$ be the tournament with $V(D) = \mathbb{Z}_n$ such that $(v, v + s) \in A(D)$ for every $v \in \mathbb{Z}_n$ and $s \in \{ 1, 2, \ldots, \frac{n}{2} - 1 \}$, and $(v, v + \frac{n}{2}) \in A(D)$ for every $v \in \{ 0, 1, 2, \ldots, \frac{n}{2} - 1 \}$. Then $D$ is universally decomposable.
\end{corollary}

\begin{figure}[H]
    \centering
    \begin{tikzpicture}
        \tikzstyle{vertex}=[draw,circle,minimum size=4pt,inner sep=1pt,fill=black]
        \tikzstyle{arcone}=[draw,thick,-{Stealth[length=2mm]},green!50!black]
        \tikzstyle{arctwo}=[draw,thick,-{Stealth[length=2mm]},blue!90!black]
        \tikzstyle{arcthree}=[draw,thick,-{Stealth[length=2mm]},red!90!black]
        \tikzstyle{arcfour}=[draw,thick,-{Stealth[length=2mm]},gray]

        \foreach \v [evaluate=\v as \ang using 90-45*\v] in {0,...,7} {
            \node[vertex,label=\ang:{$\v$}] (v\v) at (\ang:2.5) {};
        }

        \foreach \v in {0,...,7} {
            \pgfmathtruncatemacro{\a}{mod(\v+1,8)}
            \path[arcone] (v\v) -- (v\a);
        }
        \foreach \v in {0,...,7} {
            \pgfmathtruncatemacro{\b}{mod(\v+2,8)}
            \path[arctwo] (v\v) -- (v\b);
        }
        \foreach \v in {0,...,7} {
            \pgfmathtruncatemacro{\c}{mod(\v+3,8)}
            \path[arcthree] (v\v) -- (v\c);
        }
        \foreach \v in {0,...,3} {
            \pgfmathtruncatemacro{\d}{\v+4}
            \path[arcfour] (v\v) -- (v\d);
        }
    \end{tikzpicture}
    \caption{The universally decomposable tournament of order eight from Corollary \ref{rot_tour_cor}. The arcs of circular distance $1$, $2$, $3$ and $4$ are drawn in green, blue, red and gray, respectively.}
    \label{rot_tour_fig}
\end{figure}
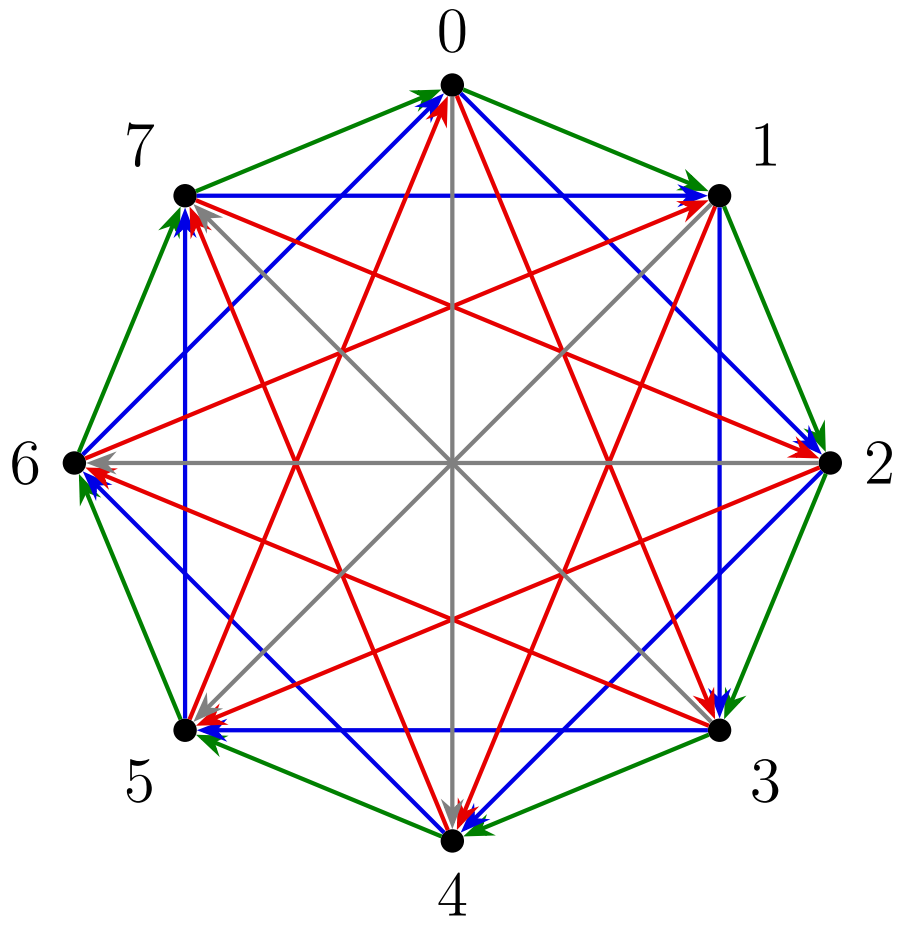

For example, the tournament of order eight from Corollary \ref{rot_tour_cor} is shown in Figure \ref{rot_tour_fig}. Theorem \ref{good_tour_th} now follows from Corollary \ref{rot_tour_cor} and the remarks at the beginning of this section concerning tournaments of odd order. We mention in passing that the following variant of Proposition \ref{tour_step_prop} also holds.

\begin{corollary}\label{tour_step_cor}
    Let $D$ be a universally decomposable tournament of even order $n \in \mathbb{N}$, and let $V^+$ and $V^-$ be the sets of vertices of $D$ with degree difference $1$ and $-1$, respectively. Let $D'$ be the tournament obtained from $D$ by adding two vertices $v^+$ and $v^-$, together with the arc $(v^+, v^-)$, the arcs $(v^+, u)$ and $(u, v^-)$ for every $u \in V^-$, and the arcs $(v^-, u)$ and $(u, v^+)$ for every $u \in V^+$. Then $D'$ is universally decomposable.
\end{corollary}
\begin{proof}
    Recall that a directed graph is universally decomposable if and only if its converse is. Hence, $\overleftarrow{D}$ is universally decomposable, and its vertices of degree difference $1$ and $-1$ are those in $V^-$ and $V^+$, respectively. Thus, by Proposition \ref{tour_step_prop} applied to $\overleftarrow{D}$, with $v^-$ and $v^+$ in the roles of $v^+$ and $v^-$, respectively, we obtain a universally decomposable tournament whose converse is precisely $D'$.
\end{proof}

\subsection{Near-regular tournaments that are not universally decomposable}\label{ssc_bad}

By Theorem \ref{good_tour_th}, there exists a universally decomposable tournament of every order. It is therefore natural to ask whether every near-regular tournament of even order is universally decomposable. Theorem \ref{bad_tour_th} shows that the answer is no. Its proof relies on a classical result of Landau \cite{Landau1953} on score sequences. The \emph{score sequence} of a tournament of order $n$ is the sequence $s_1, s_2, \ldots, s_n$ of the out-degrees of its vertices, arranged in nondecreasing order.

\begin{theorem}[\hspace{1sp}{\cite{Landau1953}}]\label{landau_th}
    Let $n \in \mathbb{N}$. A nondecreasing sequence $s_1, s_2, \ldots, s_n$ of nonnegative integers is the score sequence of a tournament if and only if $\sum_{j = 1}^k s_j \ge \binom{k}{2}$ for every $k \in \{1, 2, \ldots, n\}$, with equality for $k = n$.
\end{theorem}

\noindent
We are now in a position to prove Theorem \ref{bad_tour_th}.

\begin{proof}[Proof of Theorem \ref{bad_tour_th}]
    Let $n \ge 16$ be even, let $V^+$ and $V^-$ be disjoint sets with $|V^+| = |V^-| = \frac{n}{2}$, and choose $A \subseteq V^+$ and $B \subseteq V^-$ such that $|A| = 5$ and $|B| = 3$. Suppose that $D$ is a near-regular tournament with $V(D) = V^+ \sqcup V^-$ in which $V^+$ and $V^-$ are the sets of vertices with degree difference $1$ and $-1$, respectively, and in which every arc from $A$ to $V^-$ ends in $B$. We claim that $D$ is not universally decomposable.

    Indeed, suppose that the arcs of $D$ can be decomposed into $\frac{n}{2}$ directed trails, of which $\frac{n}{2} - 1$ have length one and one has length $\binom{n}{2} - \frac{n}{2} + 1$. Clearly, each vertex of $V^+$ is the starting vertex of exactly one of these directed trails, and each vertex of $V^-$ is the ending vertex of exactly one of them. Since $|A| = 5$, at least four vertices of $A$ are starting vertices of directed trails of length one. Each of these trails is an arc from $A$ to $V^-$, so it ends in $B$. Since $|B| = 3$, two of these directed trails end at the same vertex, which is a contradiction.

    It remains to construct such a tournament $D$, which we do by orienting the edges of the complete graph on $V^+ \sqcup V^-$. First, we orient the edges within $A$ so that the subtournament induced by $A$ is regular. Next, we orient all the edges between $A$ and $B$ towards $B$, all the edges between $A$ and $V^- \setminus B$ towards $A$, and all the edges between $A$ and $V^+ \setminus A$ towards $V^+ \setminus A$. Thus, every vertex of $A$ has out-degree $2 + 3 + (\frac{n}{2} - 5) = \frac{n}{2}$, and every arc from $A$ to $V^-$ ends in $B$.

    Finally, we orient the edges within $V(D) \setminus A$ so that every vertex of $V^+$ ends up with out-degree $\frac{n}{2}$ and every vertex of $V^-$ ends up with out-degree $\frac{n}{2} - 1$. To do this, we need a tournament on $V(D) \setminus A$ in which the vertices of $V^+ \setminus A$, $B$ and $V^- \setminus B$ have out-degrees $\frac{n}{2}$, $\frac{n}{2} - 1$ and $\frac{n}{2} - 6$, respectively. Its score sequence $s_1, s_2, \ldots, s_{n - 5}$ consists of $\frac{n}{2} - 3$ entries equal to $\frac{n}{2} - 6$, followed by three entries equal to $\frac{n}{2} - 1$ and $\frac{n}{2} - 5$ entries equal to $\frac{n}{2}$. A direct computation gives $\sum_{j = 1}^{n - 5} s_j = \binom{n - 5}{2}$, so by Theorem \ref{landau_th}, it suffices to show that $\sum_{j = 1}^k s_j \ge \binom{k}{2}$ for every $k \in \{1, 2, \ldots, n - 6\}$. If $k \le \frac{n}{2} - 3$, then
    \[
        \sum_{j = 1}^k s_j - \binom{k}{2} = k\left(\frac{n}{2} - 6\right) - \binom{k}{2} = \frac{k}{2}(n - 11 - k) \ge 0,
    \]
    since $k \le \frac{n}{2} - 3 \le n - 11$. On the other hand, if $\frac{n}{2} - 3 < k \le \frac{n}{2}$, then
    \begin{align*}
        \sum_{j = 1}^k s_j - \binom{k}{2} &= \left(\frac{n}{2} - 3\right)\left(\frac{n}{2} - 6\right) + \left(k - \frac{n}{2} + 3\right)\left(\frac{n}{2} - 1\right) - \binom{k}{2}\\
        &= \frac{1}{2}(k - 5)(n - 6 - k) \ge 0,
    \end{align*}
    since $5 \le \frac{n}{2} - 3 < k \le \frac{n}{2} < n - 6$. Finally, if $\frac{n}{2} < k \le n - 6$, then $s_j = \frac{n}{2}$ for every $j \in \{ k + 1, k + 2, \ldots, n - 5 \}$, hence
    \begin{align*}
        \sum_{j = 1}^k s_j - \binom{k}{2} &= \binom{n - 5}{2} - (n - 5 - k)\frac{n}{2} - \binom{k}{2}\\
        &= \frac{1}{2}(k - 6)(n - 5 - k) \ge 0,
    \end{align*}
    since $6 < \frac{n}{2} < k < n - 5$.
\end{proof}

\subsection{Near-regular tournaments of small even order}\label{ssc_small}

Theorems \ref{good_tour_th} and \ref{bad_tour_th} show that for every even $n \ge 16$, there exist both a near-regular tournament of order $n$ that is universally decomposable and one that is not. It is therefore natural to ask whether all near-regular tournaments of order $n$ are universally decomposable for each of the remaining even orders $n \le 14$. Proposition \ref{comp_prop} shows that the answer is yes for every even $n \le 10$.

For odd $n$, Proposition \ref{comp_prop} follows from the remarks at the beginning of this section, while for $n \in \{ 6, 8, 10 \}$, it follows from a computer search over the near-regular tournaments of order $n$. We generated these tournaments using the program \texttt{gentourng} from the \texttt{nauty} package \cite{McKPip2014}. The source code of the \texttt{Python} script that performs this search, together with the generated tournaments, is available in \cite{GitHub}. We did not extend our computer search to the cases $n \in \{12, 14\}$, so these cases remain open.

\begin{figure}[t]
    \centering
    \tikzstyle{vertex}=[draw,circle,minimum size=4pt,inner sep=1pt,fill=black]
    \tikzstyle{arcone}=[draw,thick,-{Stealth[length=2mm]},green!50!black]
    \tikzstyle{arctwo}=[draw,thick,-{Stealth[length=2mm]},blue!90!black]
    \begin{subfigure}{0.45\textwidth}
        \centering
        \begin{tikzpicture}
            \foreach \v [evaluate=\v as \ang using 90-180*\v] in {0,1} {
                \node[vertex,label=\ang:{$\v$}] (v\v) at (\ang:1.5) {};
            }
            \path[arcone] (v0) -- (v1);
        \end{tikzpicture}
        \caption{Order two.}
    \end{subfigure}
    \begin{subfigure}{0.45\textwidth}
        \centering
        \begin{tikzpicture}
            \foreach \v [evaluate=\v as \ang using 90-90*\v] in {0,...,3} {
                \node[vertex,label=\ang:{$\v$}] (v\v) at (\ang:1.5) {};
            }
            \foreach \v in {0,...,3} {
                \pgfmathtruncatemacro{\a}{mod(\v+1,4)}
                \path[arcone] (v\v) -- (v\a);
            }
            \foreach \v in {0,1} {
                \pgfmathtruncatemacro{\b}{\v+2}
                \path[arctwo] (v\v) -- (v\b);
            }
        \end{tikzpicture}
        \caption{Order four.}
    \end{subfigure}
    \caption{The unique near-regular tournaments of orders two and four. The arcs of circular distance $1$ and $2$ are drawn in green and blue, respectively.}
    \label{small_tour_fig}
\end{figure}
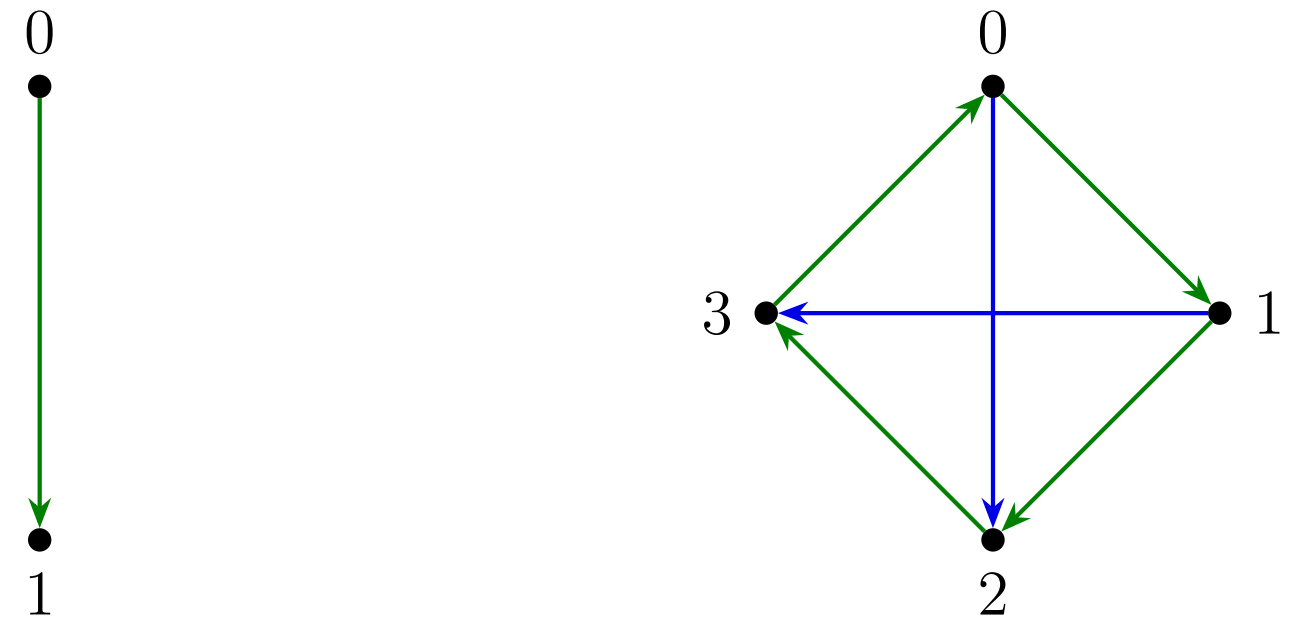

For $n \in \{2, 4\}$, there exists a unique near-regular tournament of order~$n$, up to isomorphism, and this tournament is universally decomposable by Theorem~\ref{good_tour_th}; see Figure \ref{small_tour_fig}. We conclude this subsection by giving a computer-free proof for $n = 6$ as well.

\begin{proof}[Proof of Proposition \ref{comp_prop} for $n = 6$]
    Let $V^+ \coloneqq \{ a, b, c \}$ and $V^- \coloneqq \{ d, e, f \}$, and let $D_1$, $D_2$, $D_3$ and $D_4$ be the tournaments with vertex set $V^+ \sqcup V^-$ given in Table \ref{four_tour_table}. It is straightforward to check that in each of these four tournaments, every vertex of $V^+$ has out-degree $3$ and every vertex of $V^-$ has out-degree $2$.

    Let $D$ be a near-regular tournament of order six. Without loss of generality, we can assume that $V^+$ and $V^-$ are the sets of vertices of $D$ with degree difference $1$ and $-1$, respectively, so that the vertices of $V^+$ have out-degree~$3$ and the vertices of $V^-$ have out-degree $2$. Since the sum of the out-degrees of the vertices of $V^-$ is $6$, and the subtournament induced by $V^-$ contains exactly three arcs, precisely three arcs of $D$ go from $V^-$ to $V^+$. We first show that $D$ or $\overleftarrow{D}$ is isomorphic to one of $D_1$, $D_2$, $D_3$ and $D_4$. Each of the subtournaments induced by $V^+$ and $V^-$ is either transitive or a directed triangle. Since passing to the converse interchanges the roles of $V^+$ and $V^-$, we can assume that the subtournament induced by $V^+$ is transitive or that both subtournaments are directed triangles.

\begin{table}[t]
    \centering
    \small
    \begin{tabular}{@{}c@{\qquad}c@{\qquad}c@{\qquad}c@{}}
        \hline
        Tournament & Arcs within $V^+$ & Arcs within $V^-$ & Arcs from $V^-$ to $V^+$ \\
        \hline
        $D_1$ & $(a, b), (a, c), (b, c)$ & $(d, e), (d, f), (e, f)$ & $(e, a), (f, a), (f, b)$ \\
        $D_2$ & $(a, b), (a, c), (b, c)$ & $(d, e), (e, f), (f, d)$ & $(e, a), (f, a), (d, b)$ \\
        $D_3$ & $(a, b), (b, c), (c, a)$ & $(d, e), (e, f), (f, d)$ & $(d, a), (e, b), (f, c)$ \\
        $D_4$ & $(a, b), (b, c), (c, a)$ & $(d, e), (e, f), (f, d)$ & $(d, a), (e, c), (f, b)$ \\
        \hline
    \end{tabular}
    \caption{The tournaments $D_1$, $D_2$, $D_3$ and $D_4$ used in the proof of Proposition \ref{comp_prop} for $n = 6$. All the remaining arcs go from $V^+$ to $V^-$.}
    \label{four_tour_table}
\end{table}
    
    If both subtournaments are transitive, then we can assume that $(a, b), \linebreak (a, c), (b, c) \in A(D)$ and $(d, e), (d, f), (e, f) \in A(D)$. In this case, the vertices $a$, $b$ and $c$ have two, one and zero in-neighbors in $V^-$, respectively, while $d$, $e$ and $f$ have zero, one and two out-neighbors in $V^+$, respectively. Clearly, this forces the arcs from $V^-$ to $V^+$ to be $(e, a)$, $(f, a)$ and $(f, b)$, so $D = D_1$.
    
    If the subtournament induced by $V^+$ is transitive and the one induced by $V^-$ is a directed triangle, then we can assume that $(a, b), (a, c), (b, c) \in A(D)$ and $(d, e), (e, f), (f, d) \in A(D)$. In this case, the vertices $a$, $b$ and $c$ have two, one and zero in-neighbors in $V^-$, respectively, while each vertex of $V^-$ has exactly one out-neighbor in $V^+$. Clearly, one vertex of $V^-$ sends an arc to $b$, while the other two send arcs to $a$, so by cyclically relabeling $d$, $e$ and $f$, we obtain $D = D_2$.
  
    Finally, if both subtournaments are directed triangles, then we can assume that $(a, b), (b, c), (c, a) \in A(D)$ and $(d, e), (e, f), (f, d) \in A(D)$. In this case, each vertex of $V^+$ has exactly one in-neighbor in $V^-$, and each vertex of $V^-$ has exactly one out-neighbor in $V^+$. By cyclically relabeling $d$, $e$ and $f$, we can assume that $(d, a) \in A(D)$. Then either $(e, b), (f, c) \in A(D)$ or $(e, c), (f, b) \in A(D)$, so $D = D_3$ or $D = D_4$.

    Since a directed graph is universally decomposable if and only if its converse is, we can now assume that $D \in \{ D_1, D_2, D_3, D_4 \}$. Observe that $D_1$ is precisely the tournament from Corollary \ref{rot_tour_cor} for $n = 6$, under the identification $(a, b, c, d, e, f) = (0, 1, 2, 3, 4, 5)$. Hence, $D_1$ is universally decomposable by Corollary \ref{rot_tour_cor}, and it remains to consider $D \in \{ D_2, D_3, D_4 \}$.
    
    As in Section~\ref{sc_multi}, it suffices to show that for all $x, y, z \in \mathbb{N}$ with $x \le y \le z$ and $x + y + z = 15$, the arcs of $D$ can be decomposed into three directed trails $T_1$, $T_2$ and $T_3$ of lengths $x$, $y$ and $z$, respectively. For each of the $19$ such triples, Table \ref{six_table} lists the directed trails $T_1$ and $T_2$ for $D_2$, as well as two such trails that work for both $D_3$ and $D_4$. A direct check shows that $T_1$ and $T_2$ are arc-disjoint, that both of them start in $V^+$ and end in $V^-$, that their starting and ending vertices differ, and that all the remaining arcs lie in one weak component. Therefore, the remaining arcs form an open Eulerian directed trail $T_3$ of length $z$, which completes the proof.
\end{proof}

\begin{table}[t]
    \centering
    \small
    \begin{tabular}{@{}c@{\qquad}l@{\qquad}l@{}}
        \hline
        $(x, y, z)$ & $T_1$, $T_2$ in $D_2$ & $T_1$, $T_2$ in $D_3$ and $D_4$ \\
        \hline
        $(1, 1, 13)$ & $ad,\ be$ & $ae,\ bd$ \\
        $(1, 2, 12)$ & $ad,\ bef$ & $ae,\ bcd$ \\
        $(1, 3, 11)$ & $ad,\ bcde$ & $ae,\ bcaf$ \\
        $(1, 4, 10)$ & $ad,\ beace$ & $ae,\ bcabd$ \\
        $(1, 5, 9)$ & $ad,\ beface$ & $ae,\ bcdefd$ \\
        $(1, 6, 8)$ & $ad,\ befabce$ & $ae,\ bcabdef$ \\
        $(1, 7, 7)$ & $ad,\ befabcde$ & $ae,\ bcabdefd$ \\
        $(2, 2, 11)$ & $ade,\ bef$ & $abd,\ cae$ \\
        $(2, 3, 10)$ & $ade,\ bcef$ & $abd,\ bcae$ \\
        $(2, 4, 9)$ & $ade,\ beacd$ & $abd,\ bcaef$ \\
        $(2, 5, 8)$ & $ade,\ befacd$ & $abd,\ bcafde$ \\
        $(2, 6, 7)$ & $ade,\ befabcd$ & $abd,\ bcaefde$ \\
        $(3, 3, 9)$ & $abef,\ bcde$ & $abcd,\ bdef$ \\
        $(3, 4, 8)$ & $adef,\ beacd$ & $abcd,\ bdaef$ \\
        $(3, 5, 7)$ & $adef,\ beabcd$ & $abcd,\ bdafde$ \\
        $(3, 6, 6)$ & $abef,\ bcdeace$ & $abcd,\ bdefdae$ \\
        $(4, 4, 7)$ & $abead,\ bcdef$ & $abcae,\ bdefd$ \\
        $(4, 5, 6)$ & $abead,\ bcface$ & $abcaf,\ bdaefd$ \\
        $(5, 5, 5)$ & $adeabe,\ bcfacd$ & $abcaef,\ bdafde$ \\
        \hline
    \end{tabular}
    \caption{The directed trails $T_1$ and $T_2$ used in the proof of Proposition \ref{comp_prop} for $n = 6$. Each directed trail is given by the sequence of its vertices.}
    \label{six_table}
\end{table}

\section{Minimum trail length realizability in tournaments}\label{sc_trans}

In this section, we prove Theorem \ref{trans_th}. The main tool in the proof is Lemma \ref{compress_lemma} below, which shows that for any arc $(u, v)$ of a tournament, reversing all the directed paths of length two from $v$ to $u$ cannot enlarge the set of realizable multisets of directed trail lengths. By applying this operation repeatedly, we eventually reach a transitive tournament.

\begin{lemma}\label{compress_lemma}
    Let $D$ be a tournament with $(u, v) \in A(D)$, and let $C$ be the set of all vertices $x \in V(D) \setminus \{u, v\}$ such that $(v, x), (x, u) \in A(D)$. Let $D'$ be the tournament obtained from $D$ by reversing the arcs $(v, x)$ and $(x, u)$ for every $x \in C$. Then $\mathcal{L}(D') \subseteq \mathcal{L}(D)$.
\end{lemma}
\begin{proof}
    By construction, there is no vertex $x$ such that $(v, x), (x, u) \in A(D')$. Hence, $V(D') \setminus \{u, v\}$ is partitioned into the sets
    \begin{align*}
        I &\coloneqq \{ x \in V(D') : (x, u), (x, v) \in A(D') \},\\
        O &\coloneqq \{ x \in V(D') : (u, x), (v, x) \in A(D') \},\\
        B &\coloneqq \{ x \in V(D') : (u, x), (x, v) \in A(D') \},
    \end{align*}
    and $C \subseteq B$. Therefore, in $D'$, every arc entering $u$ comes from $I$ and every arc leaving $u$ goes to $O \cup B \cup \{v\}$, while every arc entering $v$ comes from $I \cup B \cup \{u\}$ and every arc leaving $v$ goes to $O$.

    Now, fix a decomposition of $A(D')$ into directed trails $T_1, T_2, \ldots, T_k$, where $T_j = w_{j, 0} w_{j, 1} \cdots w_{j, \ell_j}$ for every $j \in \{1, 2, \ldots, k\}$. We refer to the pairs $(j, h)$ with $j \in \{1, 2, \ldots, k\}$ and $h \in \{0, 1, \ldots, \ell_j\}$ as positions, and we say that the position $(j, h)$ is occupied by the vertex $w_{j, h}$. Moreover, for all $j \in \{1, 2, \ldots, k\}$ and $h \in \{1, 2, \ldots, \ell_j\}$, we say that the arc $(w_{j, h - 1}, w_{j, h})$ leaves $w_{j, h - 1}$ at position $(j, h - 1)$ and enters $w_{j, h}$ at position $(j, h)$.

    Let $P$ be the set of all positions occupied by $u$ or $v$, and for a set $S \subseteq P$, let switching $S$ mean replacing $u$ by $v$ and $v$ by $u$ at every position of $S$. Since switching does not change the lengths of the trails, it suffices to find a set $S \subseteq P$ such that switching $S$ yields a decomposition of $A(D)$ into directed trails. To this end, let $H$ be the directed graph with vertex set $P$ whose arcs are precisely the following: for every $x \in I$, an arc from the position at which $(x, u)$ enters $u$ to the position at which $(x, v)$ enters $v$, and for every $x \in O$, an arc from the position at which $(v, x)$ leaves $v$ to the position at which $(u, x)$ leaves $u$.

    Since every arc entering $u$ comes from $I$, a position occupied by $u$ has an outgoing arc in $H$ if and only if some arc enters $u$ at this position. Moreover, such a position has an incoming arc in $H$ if and only if some arc going to $O$ leaves $u$ at this position. Similarly, since every arc leaving $v$ goes to $O$, a position occupied by $v$ has an outgoing arc in $H$ if and only if some arc leaves $v$ at this position, and it has an incoming arc in $H$ if and only if some arc coming from $I$ enters $v$ at this position. Thus, every position has at most one incoming and at most one outgoing arc in $H$, so each weak component of $H$ is a directed cycle or a directed path, possibly consisting of a single position.

    Let $M \subseteq P$ be the set of all positions at which an arc $(u, x)$ leaves $u$ or an arc $(x, v)$ enters $v$ for some $x \in B$, together with the two positions at which the arc $(u, v)$ is traversed. Since an arc leaving $u$ towards $B \cup \{v\}$ does not go to $O$ and an arc entering $v$ from $B \cup \{u\}$ does not come from $I$, no position of $M$ has an incoming arc in $H$. As a directed path has exactly one position without an incoming arc and a directed cycle has none, each weak component of $H$ contains at most one position of $M$. Let $S$ be the union of all the weak components of $H$ that contain a position at which an arc $(u, x)$ leaves $u$ or an arc $(x, v)$ enters $v$ for some $x \in C$. Then $S \cap M$ consists precisely of the positions at which the arcs $(u, x)$ and $(x, v)$ with $x \in C$ are traversed.

    We now switch $S$ and verify the result. The arcs not incident with $u$ or $v$ remain unchanged. For every $x \in I$, the positions at which $(x, u)$ enters $u$ and $(x, v)$ enters $v$ are joined by an arc of $H$, so either both of them lie in $S$ or neither does. Hence, the arcs $(x, u)$ and $(x, v)$ are either exchanged or left unchanged, and the same holds for the arcs $(u, x)$ and $(v, x)$ with $x \in O$. For every $x \in C$, the arcs $(u, x)$ and $(x, v)$ become $(v, x)$ and $(x, u)$, respectively. Finally, the arcs $(u, x)$ and $(x, v)$ with $x \in B \setminus C$, as well as the arc $(u, v)$, remain unchanged. Therefore, switching $S$ turns $T_1, T_2, \ldots, T_k$ into a decomposition of $A(D)$ into directed trails of the same lengths, which completes the proof.
\end{proof}

\noindent
We are now in a position to prove Theorem \ref{trans_th}.

\begin{proof}[Proof of Theorem \ref{trans_th}]
    If $D$ is transitive, then $D$ is isomorphic to $\mathrm{TT}_n$, so $\mathcal{L}(D) = \mathcal{L}(\mathrm{TT}_n)$. Now, suppose that $D$ is not transitive. Then $D$ contains a directed triangle $u v x u$, where we can assume that $u$ has the largest out-degree among $u$, $v$ and $x$. We apply Lemma \ref{compress_lemma} to the arc $(u, v)$. Since $(v, x), (x, u) \in A(D)$, the corresponding set $C$ satisfies $c \coloneqq |C| \ge 1$. In the resulting tournament $D'$, the out-degree of $u$ increases by $c$, the out-degree of $v$ decreases by $c$, and all the other out-degrees remain unchanged. Thus, the sum of the squares of the out-degrees increases by
    \begin{align*}
        &\left(d_D^+(u) + c\right)^2 + \left(d_D^+(v) - c\right)^2 - d_D^+(u)^2 - d_D^+(v)^2\\
        &\qquad = 2c\left(d_D^+(u) - d_D^+(v)\right) + 2c^2 > 0.
    \end{align*}
    Since this sum is bounded from above by $n(n - 1)^2$, by repeating the procedure, we obtain tournaments $D = D_0, D_1, \ldots, D_r$ such that $D_r$ is transitive and $\mathcal{L}(D_{j + 1}) \subseteq \mathcal{L}(D_j)$ for every $j \in \{0, 1, \ldots, r - 1\}$. Therefore, $\mathcal{L}(\mathrm{TT}_n) = \mathcal{L}(D_r) \subseteq \mathcal{L}(D)$.

    It remains to show that the inclusion is strict. Since $\mathrm{TT}_n$ contains no directed cycle, every directed trail in $\mathrm{TT}_n$ is a path, and hence has length at most $n - 1$. Therefore, it suffices to construct a directed trail of length~$n$ in~$D$. Indeed, such a trail, together with all the remaining arcs taken as trails of length one, shows that the multiset consisting of one entry $n$ and $\binom{n}{2} - n$ entries $1$ belongs to $\mathcal{L}(D)$, but not to $\mathcal{L}(\mathrm{TT}_n)$.

    We first observe that if a directed trail $w_0 w_1 \cdots w_\ell$ in $D$ does not visit some vertex $z$, then $D$ contains a directed trail of length $\ell + 1$ that visits $z$, as well as all the vertices visited by $w_0 w_1 \cdots w_\ell$. Indeed, if $(z, w_0) \in A(D)$, then $z w_0 w_1 \cdots w_\ell$ is the desired trail, and if $(w_\ell, z) \in A(D)$, then $w_0 w_1 \cdots w_\ell z$ is the desired trail. Otherwise, we have $(w_0, z), (z, w_\ell) \in A(D)$, so the largest $j \in \{ 0, 1, \ldots, \ell \}$ such that $(w_j, z) \in A(D)$ satisfies $j < \ell$ and $(z, w_{j + 1}) \in A(D)$. In this case, $w_0 \cdots w_j z w_{j + 1} \cdots w_\ell$ is the desired trail.

    Now, recall that $D$ contains the directed triangle $u v x u$, which is a closed directed trail of length three that visits three vertices. Each application of the above observation increases both the length of the trail and the number of vertices it visits by one. Therefore, by applying the observation $n - 3$ times, we obtain a directed trail of length $n$ in $D$, which completes the proof.
\end{proof}

\section{Conclusion}\label{sc_conc}

In this paper, we studied the decomposability into trails of tournaments and complete multigraphs. In Section \ref{sc_multi}, we gave a new inductive proof of Theorem~\ref{initial_th}. The same argument showed that all complete multigraphs $K_n^p$ are universally decomposable.

In Section \ref{sc_tour}, we turned to tournaments. For odd orders, universal decomposability is easily seen to be equivalent to regularity, so our focus was on tournaments of even order. Using a similar argument as in Section~\ref{sc_multi}, we showed that universal decomposability is preserved under a suitable extension by two vertices, which yielded a universally decomposable tournament of every even order. On the other hand, we constructed a near-regular tournament that is not universally decomposable for every even order $n \ge 16$, and we showed that all near-regular tournaments of order $n \le 11$ are universally decomposable, using a computer search for the even orders. Finally, in Section \ref{sc_trans}, we considered a related extremal problem and proved that the transitive tournament realizes the fewest multisets of directed trail lengths among all tournaments of a given order.

Our results leave the orders $12$ and $14$ unresolved, which leads to the following problem.

\begin{problem}
    For each $n \in \{ 12, 14 \}$, determine whether all near-regular tournaments of order $n$ are universally decomposable.
\end{problem}

Beyond the question of which orders admit near-regular tournaments that are not universally decomposable, it is natural to ask how common such tournaments are. For every even $n \in \mathbb{N}$, let $\rho(n)$ denote the proportion of universally decomposable tournaments among all the near-regular tournaments of order $n$, up to isomorphism. By Theorem~\ref{good_tour_th}, we have $\rho(n) > 0$ for every even $n \in \mathbb{N}$, while Proposition~\ref{comp_prop} gives $\rho(n) = 1$ for every even $n \le 10$, and Theorem~\ref{bad_tour_th} gives $\rho(n) < 1$ for every even $n \ge 16$. The near-regular tournaments constructed in the proof of Theorem~\ref{bad_tour_th} rely on a rather rigid local structure, which suggests that tournaments of this kind might be rare. We therefore conclude the paper with the following problem.

\begin{problem}
    Determine the asymptotic behavior of $\rho(2k)$ as $k \to \infty$. In particular, find nontrivial lower and upper bounds on $\rho(2k)$, determine whether $\lim_{k \to \infty} \rho(2k)$ exists, and if it does, find its value. Is it true that $\lim_{k \to \infty} \rho(2k) = 1$?
\end{problem}

\section*{Declarations}
\noindent\emph{Generative AI and AI-assisted technologies.} 
The authors used the AI-assisted systems ChatGPT and Claude to assist with the writing, with the development and verification of parts of the mathematical proofs in Sections \ref{sc_tour} and \ref{sc_trans}, and with the development of the \texttt{Python} code used for the computer search in Subsection \ref{ssc_small}. All AI-generated output was critically reviewed and verified by the authors.
\smallskip

\noindent\emph{Funding.} I.~Damnjanovi\'c was supported in part by the Ministry of Science, Technological Development and Innovation of the Republic of Serbia, grant number 451-03-34/2026-03/200102, and the Science Fund of the Republic of Serbia, grant \#6767, Lazy walk counts and spectral radius of threshold graphs --- LZWK.
\smallskip

\noindent\emph{Competing interests.} The authors declare no competing interests.
\smallskip

\noindent\emph{Data and code availability.} The source code of the \texttt{Python} script used in the proof of Proposition \ref{comp_prop}, together with the lists of near-regular tournaments on which it was executed, is publicly available in \cite{GitHub}. These lists were generated by the program \texttt{gentourng} from the \texttt{nauty} package \cite{McKPip2014}.

\end{document}